\documentclass[11pt,reqno]{amsart}
\usepackage[T1]{fontenc}
\usepackage{lmodern}
\usepackage{amsmath,amssymb,mathtools}
\usepackage[margin=29mm,headheight=14pt]{geometry}
\usepackage{microtype}
\usepackage[unicode,hidelinks,bookmarksnumbered]{hyperref}
\hypersetup{
  pdftitle={The minimum norm of the Cauchy singular integral on rays and a conjecture of Galperin and Krupnik},
  pdfauthor={Ren Hu and Hua Liu},
  pdfsubject={Singular integral operators},
  pdfkeywords={Cauchy singular integral, essential norm, Mellin transform, angular gaps}
}

\newtheorem{theorem}{Theorem}[section]
\newtheorem{proposition}[theorem]{Proposition}
\newtheorem{lemma}[theorem]{Lemma}
\newtheorem{corollary}[theorem]{Corollary}
\theoremstyle{remark}
\newtheorem{remark}[theorem]{Remark}
\numberwithin{equation}{section}
\newcommand{\R}{\mathbb R}
\newcommand{\C}{\mathbb C}
\newcommand{\ii}{\mathrm{i}}
\newcommand{\dd}{\mathop{}\!\mathrm{d}}
\newcommand{\ess}{\mathrm{ess}}
\newcommand{\norm}[1]{\lVert #1\rVert}
\newcommand{\Fone}{\mathcal F_1}
\newcommand{\paperdoi}[1]{\href{https://doi.org/#1}{\nolinkurl{doi:#1}}}
\newcommand{\preprintid}[1]{\href{https://arxiv.org/abs/#1}{\nolinkurl{arXiv:#1}}}
\DeclareMathOperator{\diag}{diag}
\DeclareMathOperator{\tr}{tr}
\DeclareMathOperator{\re}{Re}
\DeclareMathOperator{\pv}{p.v.}

\title[The minimum norm of the Cauchy singular integral on rays]
{The minimum norm of the Cauchy singular integral on rays and a conjecture of Galperin and Krupnik}

\author[Ren Hu]{Ren Hu}
\address[Ren Hu]{School of Computing and Information Technology,
  Great Bay University, University Road No. 16, Dongguan 523000, China}
\address[Ren Hu]{Tsinghua Shenzhen International Graduate School,
  Tsinghua University, Xili University Town, Nanshan District,
  Shenzhen 518055, Guangdong, China}
\email{\href{mailto:renhu@gbu.edu.cn}{renhu@gbu.edu.cn}}

\author[Hua Liu]{Hua Liu}
\address[Hua Liu]{Department of Mathematics,
  Tianjin University of Technology \& Education, Tianjin 300222, P. R. China}
\email{\href{mailto:daliuhua@163.com}{daliuhua@163.com}}
\thanks{Hua Liu is the corresponding author.}

\date{}

\begin{document}

\begin{abstract}
In 2008, Krupnik and Spitkovsky showed that the minimum norm of the Cauchy singular integral on $m=2n$ distinct rays from a common point is $\cot(\pi/(2m))$ on $L^2$ with respect to arclength. We characterize all configurations attaining this minimum. They are precisely those for which the first discrete Fourier coefficient of the cyclic sequence of angular gaps vanishes. In particular, the norm on any $n$ distinct concurrent lines, or on any $n$ distinct circles through two common points, is $\cot(\pi/(4n))$, as conjectured by Galperin and Krupnik. We answer Krupnik's converse question in the negative. Six rays with alternating gaps of $30$ and $90$ degrees give the smallest counterexample. We express the Mellin symbol, up to norm-preserving factors, as the Cayley transform of a weighted shift. Diagonal similarity and interpolation reduce the upper bound to configurations with two or three positive gaps. Eliminating the intervening variables gives a quadratic form of order at most three. We also provide a formal verification of the main results in Lean.
\end{abstract}

\maketitle

\section{Introduction}\label{sec:intro}

The norm of the Cauchy singular integral on two rays depends on the angle between them~\cite[p.~618]{KS}. Extending two noncollinear rays from a common point to full lines gives the same norm $1+\sqrt{2}$ for every angle of intersection~\cite[Theorem~1]{GK}. Opposite rays already form a single line, on which the norm is $1$. Galperin and Krupnik~\cite{GK} asked whether the same independence of the angles holds for an arbitrary number of distinct concurrent lines. We prove their conjecture and determine all systems of rays with the same minimum norm. Starting with six rays, the minimum can occur even when no two rays are opposite.

\subsection{The extremal problem}

We use complex $L^2(\Gamma,|dt|)$ with arclength measure and the normalization
\begin{equation}\label{eq:cauchy}
  S_\Gamma f(z)=\frac{1}{\pi\ii}\pv\int_\Gamma
        \frac{f(t)}{t-z}\,\dd t .
\end{equation}
We first take \eqref{eq:cauchy} on the dense class of functions that are smooth and compactly supported on the open arcs away from nodes and endpoints. At a regular point $z$ the principal value is the limit obtained by integrating over $|t-z|>\epsilon$ as $\epsilon\downarrow0$. We write $S_\Gamma$ for the unique bounded extension to $L^2(\Gamma,|dt|)$.

The differential in \eqref{eq:cauchy} is oriented. Reversing the orientation on any collection of arcs amounts to multiplying the input by a function with values in $\{1,-1\}$. This preserves both the operator norm and the essential norm
\[
  \norm{S_\Gamma}_{\ess}
   =\inf\{\norm{S_\Gamma-K}:K\text{ is compact}\}.
\]
We use alternating orientations on rays in cyclic order.

Let $m=2n$, $n\ge1$. After a translation and a rotation, the rays and their angular gaps can be written as
\begin{equation}\label{eq:rays}
\begin{gathered}
 \Gamma=\bigcup_{j=0}^{m-1}e^{\pi\ii\theta_j}\R_+,\qquad
 0=\theta_0<\theta_1<\cdots<\theta_{m-1}<\theta_m=2,\\
 g_j=\theta_{j+1}-\theta_j,\qquad
 \sum_{j=0}^{m-1}g_j=2,\qquad g_j>0.
\end{gathered}
\end{equation}
Thus the last gap closes the circle, and all gaps are measured in units of $\pi$. Write
\begin{equation}\label{eq:notation}
 \alpha=\frac{\pi}{m},\qquad L_m=\cot\frac{\alpha}{2},\qquad
 \Fone(g)=\sum_{j=0}^{m-1}g_j e^{2\ii j\alpha}.
\end{equation}
The phase in $\Fone$ uses the index $j$ in the cyclic ordering. In particular, the vanishing of $\Fone$ is independent of the starting ray and the direction in which the rays are listed.

Krupnik and Spitkovsky~\cite[Theorem~1.1]{KS} proved that
\begin{equation}\label{eq:known}
 L_m\le \norm{S_\Gamma}=\norm{S_\Gamma}_{\ess}
       <\cot\frac{\pi}{4m}.
\end{equation}
Every value in this interval occurs, and equally spaced rays attain the lower endpoint. Our main result describes the full set of configurations at that endpoint.

\begin{theorem}[Minimum norm]\label{thm:main}
For the rays in \eqref{eq:rays},
\begin{equation}\label{eq:main}
  \norm{S_\Gamma}=\norm{S_\Gamma}_{\ess}=L_m
     \quad\Longleftrightarrow\quad \Fone(g)=0.
\end{equation}
If $m\ge4$ and $\Fone(g)=0$, then
$\norm{S_\Gamma f}_2<L_m\norm{f}_2$ for every nonzero $f\in L^2(\Gamma,|dt|)$.
\end{theorem}

A system of $2n$ rays consists of $n$ full lines precisely when $g_{j+n}=g_j$ for $0\le j<n$. These equalities make the two halves of the sum in \eqref{eq:notation} cancel. A fractional linear change of variables then gives the circle version of the conjecture. We will also prove the line case separately, before treating the general condition in \eqref{eq:main}.

\begin{theorem}[A conjecture of Galperin and Krupnik]\label{thm:G}
Let $\Gamma$ be the union of $n$ distinct generalized circles in the Riemann sphere through two prescribed distinct points. Then
\begin{equation}\label{eq:G}
  \norm{S_\Gamma}=\norm{S_\Gamma}_{\ess}=\cot\frac{\pi}{4n}.
\end{equation}
In particular, \eqref{eq:G} holds for $n$ distinct straight lines through a common point.
\end{theorem}

Here a generalized circle is a circle or a straight line completed by the point at infinity. We always use Euclidean arclength in the finite plane.

Krupnik~\cite[Question~12, p.~384]{Ksurvey} asked whether equality at the lower endpoint of \eqref{eq:known} characterizes systems of full lines. The answer depends on the number of rays.

\begin{corollary}\label{cor:converse}
For $m=2n$, every minimizing configuration consists of $n$ lines if and only if $n=1$ or $n=2$. The six directions
\begin{equation}\label{eq:six}
  0^\circ,\quad 30^\circ,\quad 120^\circ,\quad
  150^\circ,\quad 240^\circ,\quad 270^\circ
\end{equation}
give a configuration of norm $2+\sqrt3$ without an opposite pair.
\end{corollary}

\begin{proof}
For $m=2$, the equation $\Fone(g)=0$ says $g_0=g_1$. For $m=4$ it says $g_0=g_2$ and $g_1=g_3$. In \eqref{eq:six} the gaps alternate between $1/6$ and $1/2$, so each of the two sums over even and odd indices vanishes. The six directions are disjoint from their translates by $180^\circ$.

For every even $m\ge6$, put
\[
  g_j=\frac{2}{m}+\varepsilon\cos\frac{6\pi j}{m},
  \qquad 0<|\varepsilon|<\frac{2}{m}.
\]
These gaps are positive and sum to $2$. The frequencies in the sum defining $\Fone(g)$ are $1,4,-2$, none divisible by $m$. Hence Theorem~\ref{thm:main} gives equality, although $g_n\ne g_0$.
\end{proof}

For $m\ge4$ the three real constraints on a minimizing gap vector are independent, and the equal-gap vector is strictly positive. Thus, with a starting ray fixed, the space of minimizing gaps has dimension $m-3$. The systems of lines form a subset of dimension $n-1$.

\subsection{Earlier work}

For a composite contour made up of piecewise Lyapunov curves with a common point, Nyaga~\cite[Theorem~2 and \S4]{Neagu} obtained lower bounds for essential norms in weighted spaces and computed the unweighted $L^2$ value for the coordinate axes. Feldman, Krupnik and Spitkovsky~\cite[Theorem~3.1]{FKS} found the constant $\cot(\pi/(4n))$ for $n$ parallel lines. Their result also applies to circles with a common point of tangency. The two distinct common points in Theorem~\ref{thm:G} lead instead to concurrent lines.

Galperin and Krupnik~\cite[Theorem~1]{GK} proved the lower bound in \eqref{eq:G} and equality for $n\le3$. They conjectured equality for every $n$ and gave an equivalent extremal problem for a real skew-symmetric matrix~\cite[(19), p.~14]{GK}. Krupnik and Spigel~\cite{KSp} studied the related minimum for two intersecting curves. Rodman and Spitkovsky~\cite[\S3.1]{RS} applied the bounds for concurrent lines to numerical ranges. The proof of the equally spaced case in~\cite[\S3]{KS} uses generalized circulants. Krupnik's survey~\cite[\S5]{Ksurvey} brings together the norm estimates and the converse question.

\subsection{The method}

At zero Mellin frequency all systems of $m$ rays give the same matrix norm $L_m$. Thus the issue is to bound every other frequency by this value. In Section~\ref{sec:symbol} we retain the full Cauchy symbol and express it, up to isometries and a transpose, as a Cayley transform. For each fixed frequency, changing the gaps acts by diagonal similarity. Interpolation therefore reduces an upper bound on a polytope of gaps to its vertices.

For lines the vertices have two positive gaps. In Section~\ref{sec:lines} a discrete sine interpolation eliminates all variables between them, and two terms of opposite sign cancel. This proves Theorem~\ref{thm:G}. For general rays a first variation at zero frequency forces $\Fone(g)=0$. With this additional condition the vertices have at most three positive gaps. Section~\ref{sec:three} reduces the remaining estimate to a $3\times3$ determinant whose sign follows from strict convexity of the hyperbolic sine on the positive half-line. Section~\ref{sec:consequences} treats the maximizing frequency, norm attainment and applications to curves. Appendix~\ref{app:alternating} gives an independent proof for the example in Corollary~\ref{cor:converse}. Appendix~\ref{app:transfer} gives a second proof of the vertex estimates by transfer matrices.

\section{The Mellin symbol as a Cayley transform}\label{sec:symbol}

For $v\in\C^m$ use the antiperiodic extension $v_{j+m}=-v_j$ and let $(Uv)_j=v_{j+1}$. For $h\in\R$ define
\begin{equation}\label{eq:WB}
 W=W_g(h)=\diag(e^{-hg_j})U,\qquad
 B_g(h)=(I+W)(I-W)^{-1}.
\end{equation}
Throughout, a matrix norm is the Euclidean operator norm. The sum of the gaps implies $W^m=-e^{-2h}I$. In particular, both $I-W$ and $I+W$ are invertible since $m$ is even. These facts continue to hold on the closed simplex
\[
  \Delta_m=\left\{g\in[0,\infty)^m:\ \sum_jg_j=2\right\}.
\]
We use its boundary only for finite matrices at a fixed frequency. The contours in \eqref{eq:rays} always have distinct rays.

\begin{proposition}\label{prop:symbol}
For the rays in \eqref{eq:rays},
\begin{equation}\label{eq:sup}
  \norm{S_\Gamma}=\norm{S_\Gamma}_{\ess}
    =\sup_{h\in\R}\norm{B_g(h)},\qquad
  \norm{B_g(0)}=L_m .
\end{equation}
More precisely, under a unitary transformation $S_\Gamma$ becomes multiplication by $B_g(\pi\xi)^T E$, where $E=\diag((-1)^j)_{j=0}^{m-1}$.
\end{proposition}

\begin{proof}
Orient the even rays outwards and the odd rays inwards. Write $f_j(r)=f(re^{\pi\ii\theta_j})$, $\varepsilon_j=(-1)^j$ and $\Delta_{jk}=\theta_k-\theta_j$. For $f_j\in C_c^\infty(0,\infty)$ we have
\[
 (S_\Gamma f)_j(r)=\frac1{\pi\ii}\sum_{k=0}^{m-1}\varepsilon_k
  \pv\int_0^\infty \frac{f_k(t)}{t-r e^{-\pi\ii\Delta_{jk}}}\,\dd t .
\]
Only the diagonal term requires a principal value. The change of variables $r=e^u$ gives a unitary map $\mathcal L$ onto $L^2(\R;\C^m)$ by $F_j(u)=e^{u/2}f_j(e^u)$. Taking $t=e^{u+v}$ gives
\begin{equation}\label{eq:logkernel}
 (\mathcal L S_\Gamma f)_j(u)=\frac1{\pi\ii}\sum_k\varepsilon_k
 \pv\int_\R K_{\Delta_{jk}}(v)F_k(u+v)\,\dd v,
 \qquad K_\Delta(v)=\frac{e^{v/2}}{e^v-e^{-\pi\ii\Delta}} .
\end{equation}
For $0<|\Delta|<2$, the kernel belongs to $L^1(\R)$. For $\Delta=0$ it is $1/(2\sinh(v/2))=1/v+O(v)$ at the origin. At fixed $r$, a symmetric cut of radius $\eta$ in $t$ deletes lengths $-\log(1-\eta/r)$ and $\log(1+\eta/r)$ on the two sides of $v=0$. For a test function the integrand is $F_j(u)/v+O_u(1)$ near zero. The difference between the two truncations of the singular term is controlled by the logarithm of the ratio of the deleted lengths, which tends to zero. Thus we may take the principal value in \eqref{eq:logkernel} symmetrically in $v$.

We use the unitary Fourier transform with phase $e^{-\ii u\xi}$. To justify the transform of the diagonal term, subtract $\mathbf 1_{\{|v|<1\}}/v$ from $K_0$. The remainder is integrable, and the multipliers of the truncated singular part are
\[
 2\ii\int_\epsilon^1\frac{\sin(\xi v)}{v}\,\dd v .
\]
These multipliers are uniformly bounded in $\epsilon\in(0,1)$ and $\xi\in\R$ by the boundedness of the sine integral. They converge pointwise as $\epsilon\downarrow0$, so Plancherel's theorem and dominated convergence give an $L^2$ limit for each $L^2$ input. On the test class, a subsequence converges almost everywhere to this limit, while the pointwise principal value exists by the preceding calculation. The two limits therefore agree almost everywhere on that class.

Set $\sigma=1/2+\ii\xi$ and $h=\pi\xi$. The shift $u+v$ contributes the factor $e^{\ii v\xi}$, so the multiplier before the orientation sign is
\[
 b_\Delta(h)=\frac1{\pi\ii}\pv\int_0^\infty
       \frac{y^{\sigma-1}}{y-e^{-\pi\ii\Delta}}\,\dd y .
\]
For $0<\re\sigma<1$ the beta integral and analytic continuation give
\[
 \int_0^\infty\frac{y^{\sigma-1}}{y+a}\,\dd y
      =\frac{\pi a^{\sigma-1}}{\sin(\pi\sigma)},\qquad |\arg a|<\pi .
\]
Averaging the limits at $a=-1\pm\ii\epsilon$ gives $-\pi\cot(\pi\sigma)$ for the principal value integral with denominator $y-1$. Indeed, near $1$ one can subtract $1$ from the numerator on a symmetric interval before passing to the limit. For $\Delta>0$ the principal argument of $-e^{-\pi\ii\Delta}$ is $\pi(1-\Delta)$, and for $\Delta<0$ it is $-\pi(1+\Delta)$. We obtain
\begin{equation}\label{eq:bdelta}
 b_\Delta(h)=
 \begin{cases}
  \tanh h,&\Delta=0,\\
  -e^{\pi\ii\Delta/2}e^{-h(1-\Delta)}/\cosh h,&0<\Delta<2,\\
  \phantom{-}e^{\pi\ii\Delta/2}e^{h(1+\Delta)}/\cosh h,&-2<\Delta<0 .
 \end{cases}
\end{equation}

Now expand the geometric sum in \eqref{eq:WB}. Writing $B=B_g(h)$ gives
\[
 B=\frac{(1-e^{-2h})I+2\sum_{\ell=1}^{m-1}W^\ell}{1+e^{-2h}} .
\]
Thus $B_{jj}=\tanh h$ and, for $j<k$,
\begin{equation}\label{eq:entries}
 B_{jk}=\frac{e^{h(1-\Delta_{jk})}}{\cosh h},\qquad
 B_{kj}=-\frac{e^{-h(1-\Delta_{jk})}}{\cosh h}.
\end{equation}
The minus sign comes from the single passage across the end of the antiperiodic cycle. By \eqref{eq:bdelta} the multiplier of the original operator is
\[
 D^*M_g(h)D,\qquad D=\diag(e^{\pi\ii\theta_j/2}),\qquad
 M_g(h)=B_g(h)^T E .
\]
In particular $\norm{M_g(h)}=\norm{B_g(h)}$. These norms are continuous in $h$ and tend to $1$ at both ends of the real line, by \eqref{eq:entries} and positivity of the gaps. This proves boundedness and the norm formula.

For completeness, let $d$ be strictly below the supremum in \eqref{eq:sup}. There are a unit vector $v$ and a bounded open interval $J$ on which $\norm{M_g(\pi\xi)v}>d$. Choose disjoint subintervals $J_k$ of positive length in $J$. The functions $|J_k|^{-1/2}\mathbf 1_{J_k}v$ form an orthonormal sequence. Every compact operator sends this sequence to zero in norm, whereas multiplication by $M_g(\pi\xi)$ sends each term to a function of norm at least $d$. This proves the essential norm formula.

Finally $W_g(0)=U$ is unitary with eigenvalues $e^{(2k+1)\ii\alpha}$, $0\le k<m$. Hence
\[
 \norm{B_g(0)}=\max_{0\le k<m}
          \left|\cot\frac{(2k+1)\alpha}{2}\right|=L_m . \qedhere
\]
\end{proof}

\subsection{The skew-symmetric symbol}\label{sec:skew}

We record the connection with the matrices of~\cite{GK,KS} to distinguish the two norm constants. Since $EWE=-W$, we have $EBE=B^{-1}$ and $M_g(h)^2=I$. Set $C=(M_g-M_g^*)/2$. For $j<k$ put $s_{jk}=\Delta_{jk}/2$ and $x=(1+e^{2h})^{-1}$. Formula~\eqref{eq:entries} gives
\begin{equation}\label{eq:KS}
 C_{jk}=(-1)^{j+1}(1-x)^{1-s_{jk}}x^{s_{jk}}
        +(-1)^{k+1}(1-x)^{s_{jk}}x^{1-s_{jk}} .
\end{equation}
This is entry $(j+1,k+1)$ of the matrix in~\cite[(2.1)]{KS}. In particular $h=0$ corresponds to $x=1/2$.

Let $t=\norm{B_g(h)}$. In the polar decomposition $M_g=VH$ we have $M_g^*=(M_g^{-1})^*=VH^{-1}$. As $M_g$ and $M_g^*$ have the same singular values, the extreme eigenvalues of $H$ are $t$ and $1/t$. Thus
\begin{equation}\label{eq:half}
  \norm{C}=\tfrac12\norm{H-H^{-1}}=\tfrac12(t-t^{-1}).
\end{equation}
For a system of lines, separating the even and odd index differences in \eqref{eq:KS} gives the hyperbolic functions of~\cite[(14)--(15)]{GK}. More explicitly, set $\beta_j=\theta_{j-1}$ for $1\le j\le m$. For $1\le p<q\le m$, put $\delta=\beta_q-\beta_p-1$. The upper triangular entries of $-C$ at frequency $-h$, in one-based indexing, are
\[
 \frac{(-1)^{p+1}}{\cosh h}
 \begin{cases}
   \cosh(h\delta),&q-p\text{ even},\\
   \sinh(h\delta),&q-p\text{ odd}.
 \end{cases}
\]
An overall sign or a frequency reversal leaves the spectral radius unchanged, since reversal conjugates the matrix by $E$. A real skew-symmetric matrix is normal. Consequently, by \eqref{eq:half}, the spectral radius $r(h)$ in~\cite[(19)]{GK} satisfies
\begin{equation}\label{eq:GK}
  r(h)=\tfrac12\big(\norm{B_g(h)}-\norm{B_g(h)}^{-1}\big),
  \qquad r(0)=\cot\frac{\pi}{m}.
\end{equation}

\section{Elimination of the interior variables and the conjecture}\label{sec:lines}

\subsection{Interpolation at a fixed frequency}

The dependence of the entries in \eqref{eq:entries} on the gaps can be absorbed into a diagonal similarity. We give the short interpolation argument. The log-convexity used here is also a special case of Bourin and Lee~\cite[Theorem~1.2]{BL}, with their two positive matrices inverse to each other. Ordinary convexity of the largest singular value under commuting diagonal scalings, as in~\cite{Tsing}, would suffice for the upper bound.

\begin{lemma}\label{lem:convex}
For each fixed $h\in\R$ the function $g\mapsto\log\norm{B_g(h)}$ is convex on $\Delta_m$.
\end{lemma}

\begin{proof}
For $g,g'\in\Delta_m$ let $d_j=\sum_{k<j}(g'_k-g_k)$, so that $d_0=d_m=0$. Put $D(z)=\diag(e^{hzd_j})_{j=0}^{m-1}$. Since $d_j-d_{j+1}=g_j-g'_j$, including at the last step,
\[
 D(t)W_g(h)D(t)^{-1}=W_{(1-t)g+tg'}(h).
\]
The same identity holds with $B$ in place of $W$. The entire matrix function $D(z)B_g(h)D(z)^{-1}$ is bounded on $0\le\re z\le1$. The factors $D(\ii y)$ are unitary. Applying the three-lines theorem to the matrix elements between arbitrary unit vectors gives
\begin{equation}\label{eq:convex}
 \norm{B_{(1-t)g+tg'}(h)}
 \le \norm{B_g(h)}^{1-t}\norm{B_{g'}(h)}^t,\qquad 0\le t\le1 .
 \qedhere
\end{equation}
\end{proof}

\subsection{A quadratic form on the cycle}

From now on write $c=\cos\alpha$, $s=\sin\alpha$ and $r_j=e^{-hg_j}$. Define
\begin{equation}\label{eq:A}
 A_g(h)=c(I+W^*W)-W-W^*,\qquad
 q(u,w)=c(|u|^2+|w|^2)-2\re(\bar u w).
\end{equation}
Since $(L_m^2-1)/(L_m^2+1)=c$, we have
\begin{align}
 \frac{L_m^2\norm{(I-W)v}^2-\norm{(I+W)v}^2}{L_m^2+1}
 &=v^*A_g(h)v \notag\\
 &=\sum_{j=0}^{m-1} q(v_j,r_jv_{j+1}). \label{eq:energy}
\end{align}
Recall that $v_m=-v_0$. As $I-W$ is invertible,
\begin{equation}\label{eq:psd}
  \norm{B_g(h)}\le L_m\quad\Longleftrightarrow\quad A_g(h)\succeq0 .
\end{equation}
The strict inequality corresponds to positive definiteness.

The vertices that occur below have many zero gaps, hence many edges with $r_j=1$. The next lemma eliminates all the variables inside a run of such edges.

\begin{lemma}[Endpoint form]\label{lem:chain}
Let $1\le\ell<m$ and $\beta=\ell\alpha$. For $z_0=u$ and $z_\ell=w$,
\begin{equation}\label{eq:segment}
 \min_{z_1,\ldots,z_{\ell-1}}\sum_{k=0}^{\ell-1}q(z_k,z_{k+1})
 =s\left[\cot\beta\,(|u|^2+|w|^2)
            -2\csc\beta\,\re(\bar u w)\right].
\end{equation}
\end{lemma}

\begin{proof}
For $\ell=1$ the formula is the definition of $q$. For $\ell>1$ the matrix on the interior variables is tridiagonal, with diagonal $2c$ and adjacent entries $-1$. Its sine eigenvectors give the least eigenvalue $2c-2\cos(\pi/\ell)>0$. The unique minimizer therefore satisfies $2cz_k=z_{k-1}+z_{k+1}$ and is given by
\[
 z_k=\frac{\sin((\ell-k)\alpha)u+\sin(k\alpha)w}{\sin\beta}.
\]
The recurrence cancels the interior terms in the energy, leaving
\[
 \re\big[\bar u(cu-z_1)+\bar w(cw-z_{\ell-1})\big].
\]
Substituting the formula for $z_k$ gives \eqref{eq:segment}.
\end{proof}

Suppose the positive gaps have indices $j_1<\cdots<j_k$, where $k\ge2$. Put $j_0=j_k-m$ and write
\begin{equation}\label{eq:cuts}
\begin{gathered}
 \ell_i=j_i-j_{i-1},\qquad \beta_i=\ell_i\alpha,\qquad
 b_i=g_{j_i},\qquad p_i=e^{-hb_i},\\
 x_i=v_{j_i+1}\quad(1\le i\le k),\qquad x_0=-x_k .
\end{gathered}
\end{equation}
Extend the weights periodically and the vector antiperiodically. Each summand of \eqref{eq:energy} is then periodic in $j$. In the segment starting at $j_{i-1}+1$ and ending with edge $j_i$, the first $\ell_i-1$ weights are one. The last term has second argument $p_i x_i$. Thus the endpoints for Lemma~\ref{lem:chain} are $x_{i-1}$ and $p_i x_i$. The $k$ values $x_1,\ldots,x_k$ are free, and the interiors of the segments are disjoint. Minimizing \eqref{eq:energy} at fixed $x$ and dividing by $s$ gives
\begin{equation}\label{eq:reduced}
 \mathcal Q(x)=\sum_{i=1}^k
 \left[
 \cot\beta_i\,(|x_{i-1}|^2+p_i^2|x_i|^2)
 -2p_i\csc\beta_i\,\re(\bar x_{i-1}x_i)
 \right].
\end{equation}
In particular $A_g(h)\succeq0$ if and only if $\mathcal Q\ge0$. If $\mathcal Q$ is positive definite, so is $A_g(h)$, since the forms on the interior variables are positive definite.

\subsection{Two positive gaps}

\begin{proof}[Proof of Theorem~\ref{thm:G} for concurrent lines]
For a system of lines, a half-turn shifts the indices by $n$. Conversely, if $g_{j+n}=g_j$, any $n$ consecutive gaps sum to one, so the rays pair into lines. With $e_j$ denoting the standard coordinate vectors, the paired gap vector has the convex decomposition
\[
 g=\sum_{j=0}^{n-1}g_j(e_j+e_{j+n}),\qquad
 \sum_{j=0}^{n-1}g_j=1 .
\]
At each vertex $e_j+e_{j+n}$ the two segments have length $n$, so that
$\beta_1=\beta_2=\pi/2$ and $p_1=p_2=e^{-h}$. Both cotangents in \eqref{eq:reduced} vanish. The remaining form is
\[
 -2e^{-h}\re\big(-\bar x_2x_1+\bar x_1x_2\big)=0.
\]
Thus each vertex satisfies \eqref{eq:psd} for every $h$. Lemma~\ref{lem:convex} gives $\norm{B_g(h)}\le L_m$ for the original gaps. Taking the supremum in $h$ and using \eqref{eq:sup} proves \eqref{eq:G} for lines.
\end{proof}

The argument keeps $h$ fixed while passing to the vertices. No interchange of the supremum over frequency with a limit of coalescing rays is needed. In the notation of \eqref{eq:GK} we have also proved the conjectured identity
\begin{equation}\label{eq:GKmax}
 \max_{h\in\R}r(h)=r(0)=\cot\frac{\pi}{2n}.
\end{equation}

\subsection{Two common points}\label{sec:mobius}

\begin{proof}[Completion of the proof of Theorem~\ref{thm:G}]
Use a M\"obius transformation $\phi$ sending the two common points to $0$ and $\infty$. Then $\Lambda=\phi(\Gamma)$ is a union of $n$ concurrent lines. We include the change of variables for use also with circular arcs, as in~\cite[Corollary~1.2]{KS}.

Write $\phi(z)=(az+b)/(cz+d)$, where $c$ here denotes a coefficient of $\phi$, and fix one square root of $ad-bc$. The function
\[
 k(z)=\frac{\sqrt{ad-bc}}{cz+d}
\]
satisfies $\phi'=k^2$ and $\phi(t)-\phi(z)=k(t)k(z)(t-z)$. Consequently $Vf=k\cdot(f\circ\phi)$ is unitary from $L^2(\Lambda,|dt|)$ onto $L^2(\Gamma,|dt|)$. With the orientations transported by $\phi$,
\[
 k(z)\frac{f(\phi(t))\,\dd\phi(t)}{\phi(t)-\phi(z)}
 =\frac{k(t) f(\phi(t))}{t-z}\,\dd t .
\]
Take $f$ smooth and compactly supported on the open rays of $\Lambda$, away also from $\phi(\infty)$ if this point is finite. Then $Vf$ belongs to the test class on $\Gamma$. At a regular point $z$ where both $z$ and $\phi(z)$ are finite, the disk cut at $\phi(z)$ pulls back to cuts of arclength $\epsilon/|\phi'(z)|+O_z(\epsilon^2)$ on the two sides of $z$. Compared with the disk cut of radius $\epsilon/|\phi'(z)|$ at $z$, the discrepancy has length $O_z(\epsilon^2)$ and the integrand there is $O_z(\epsilon^{-1})$ with respect to arclength. The resulting error tends to zero. Thus $VS_\Lambda f=S_\Gamma Vf$ on this dense class. The map $V$ carries it onto the corresponding dense class on $\Gamma$ with the exceptional points omitted, so $VS_\Lambda V^{-1}$ gives the bounded extension of \eqref{eq:cauchy}. Unitary equivalence preserves both norms, which proves the result.
\end{proof}

\section{The first Fourier coefficient and the three-gap estimate}\label{sec:three}

We now drop the pairing condition. The same Fourier coefficient arises twice. It is the off-diagonal entry, up to a nonzero scalar and conjugation, in the first variation on a two-dimensional kernel. Its vanishing then gives the barycentric coordinates needed to factor a determinant.

\subsection{Necessity at zero frequency}

\begin{proposition}\label{prop:necessary}
If $\Fone(g)\ne0$, then $\norm{B_g(h)}>L_m$ for every sufficiently small nonzero $h$.
\end{proposition}

\begin{proof}
At $h=0$ the matrix $A_g(0)=2cI-U-U^*$ has kernel spanned by the orthonormal vectors
\[
 v^\pm_j=m^{-1/2}e^{\pm\ii j\alpha},\qquad 0\le j<m .
\]
These are the eigenvectors of $U$ for the two eigenvalues of largest real part. For $m=2$ the kernel is all of $\C^2$. With $G=\diag(g_j)$ we have $W'_g(0)=-GU$, and hence
\[
 A'_g(0)=-2cU^*GU+GU+U^*G .
\]
In the basis $(v^+,v^-)$ the compression of this derivative has zero diagonal. If $\lambda=e^{-\ii\alpha}$, then its upper right entry is
\[
 \eta=(v^+)^*A'_g(0)v^-
   =2\lambda(1-c\lambda)(v^+)^*Gv^-
   =\frac{2\lambda(1-c\lambda)}{m}\overline{\Fone(g)} .
\]
The two eigenvalues of the compression are $\pm|\eta|$, with $|\eta|=2s|\Fone(g)|/m$. For $h>0$ test $A_g(h)$ on a unit eigenvector for $-|\eta|$, and for $h<0$ use one for $|\eta|$. The resulting quadratic form is $-|h|\,|\eta|+O(h^2)$. For $\eta\ne0$ this expression is negative whenever $0<|h|$ is sufficiently small. The claim follows from \eqref{eq:psd}.
\end{proof}

\subsection{The geometry of the vertices}

Consider the polytope
\[
 \mathcal P_m=\{g\in\Delta_m:\Fone(g)=0\}.
\]
Each of its vertices has at most three positive entries. Indeed, if there are more, then the real columns
\[
 (1,\cos(2j\alpha),\sin(2j\alpha))^T
\]
on the support are linearly dependent. Perturbing in both directions along a dependence preserves the constraints for sufficiently small perturbations. Equivalently, moving to the two ends of the resulting segment expresses $g$ as a convex combination of two vectors with smaller supports.

A single positive entry is impossible. Two positive entries must be at opposite roots of unity and both must equal one. These vertices were treated in Section~\ref{sec:lines}. Suppose there are three positive entries. With the notation of \eqref{eq:cuts}, the origin has barycentric coordinates $b_i/2$ in the triangle with vertices $e^{2\ii j_i\alpha}$, $1\le i\le3$. Since the coordinates are positive and the vertices are noncollinear, the origin is strictly inside. No three such vertices lie in a closed semicircle. The successive central angles are $2\beta_i$, so
\begin{equation}\label{eq:angles}
 0<\beta_i<\pi/2,\qquad \beta_1+\beta_2+\beta_3=\pi .
\end{equation}

In the rest of this section, subscripts of $a_i,b_i,p_i,t_i,u_i,d_i$ and $\beta_i$ are read modulo three. Set $t_i=\cot\beta_i$ and $u_i=\csc\beta_i$. The side opposite the vertex with index $j_i$ subtends the central angle $2\beta_{i+2}$. Taking ratios of triangle areas yields
\begin{equation}\label{eq:bary}
 b_i=\frac{2\sin(2\beta_{i+2})}{\sum_{k=1}^3\sin(2\beta_k)}
     =\frac{\cos\beta_{i+2}}{\sin\beta_i\sin\beta_{i+1}}
     =1-t_i t_{i+1}.
\end{equation}
Here we used $\sum_k\sin(2\beta_k)=4\prod_k\sin\beta_k$ and \eqref{eq:angles}. By \eqref{eq:bary}, the complementary quantities $1-b_i$ are positive and sum to one. We shall use the identities
\begin{equation}\label{eq:weights}
 a_i:=1-b_i=t_i t_{i+1}>0,\qquad
 \sum_i a_i=1,\qquad K:=t_1t_2t_3>0,\qquad t_{i+2}=K/a_i .
\end{equation}

\subsection{The three remaining variables}

\begin{lemma}\label{lem:three}
Suppose $g\in\mathcal P_m$ has exactly three positive entries. Then $A_g(h)$ is positive definite for every $h\ne0$.
\end{lemma}

\begin{proof}
In \eqref{eq:reduced} we now have $x_0=-x_3$. The matrix of $\mathcal Q$ is
\begin{equation}\label{eq:H}
 H(h)=
 \begin{pmatrix}
 d_1&-p_2u_2&p_1u_1\\
 -p_2u_2&d_2&-p_3u_3\\
 p_1u_1&-p_3u_3&d_3
 \end{pmatrix},
 \qquad d_i=p_i^2t_i+t_{i+1}.
\end{equation}
The positive sign in the top right corner is forced by antiperiodicity. Put $P=p_1p_2p_3=e^{-2h}$. Expanding the determinant gives
\begin{align}
 \det H
 &=d_1d_2d_3-\sum_i p_i^2u_i^2d_{i+1}+2Pu_1u_2u_3 \notag\\
 &=K(1+P^2)-\sum_i t_{i+2}
       \big[p_i^2+(p_{i+1}p_{i+2})^2\big]+2Pu_1u_2u_3 .
 \label{eq:det}
\end{align}
For instance, the coefficients of $p_i^2$ and $(p_{i+1}p_{i+2})^2$ in the expansion are $(t_i^2-u_i^2)t_{i+2}$ and $(t_{i+1}^2-u_{i+1}^2)t_{i+2}$, respectively. Both are $-t_{i+2}$.

Dividing \eqref{eq:det} by $2P$ and using $1-b_i=a_i$ gives
\[
 \frac{\det H}{2P}
 =K\cosh(2h)-\sum_i t_{i+2}\cosh(2a_i h)+u_1u_2u_3 .
\]
The right side vanishes at zero, since the expansion of $\cos(\beta_1+\beta_2+\beta_3)=-1$ gives $K-\sum_i t_i+u_1u_2u_3=0$. Subtracting that identity and using \eqref{eq:weights}, we find
\begin{equation}\label{eq:sinh}
 \det H=4PK\left(\sinh^2 h-
                 \sum_{i=1}^3\frac{\sinh^2(a_i h)}{a_i}\right).
\end{equation}
For $h\ne0$ strict convexity of $\sinh$ on the positive half-line gives
$|\sinh(a_i h)|<a_i|\sinh h|$, since $0<a_i<1$. Squaring, dividing by $a_i$ and summing in \eqref{eq:sinh} proves $\det H>0$.

To determine the sign of the form, consider the principal minor of \eqref{eq:H} on indices $i-1,i$. It equals
\begin{align*}
 d_{i-1}d_i-p_i^2u_i^2
 &=a_i+a_{i+1}p_{i-1}^2+a_{i-1}p_{i-1}^2p_i^2-p_i^2 .
\end{align*}
By the weighted arithmetic--geometric mean inequality,
\[
 a_i+a_{i+1}p_{i-1}^2+a_{i-1}p_{i-1}^2p_i^2
 \ \ge\ p_{i-1}^{2(1-a_i)}p_i^{2a_{i-1}}=p_i^2.
\]
The last equality follows from $p_j=e^{-hb_j}$ and $b_j=1-a_j$. The inequality is strict for $h\ne0$, since $p_{i-1}^2\ne1$. The diagonal entries of $H$ are positive by \eqref{eq:angles}. Thus $H$ is positive definite. The minimization leading to \eqref{eq:reduced} gives the same conclusion for $A_g(h)$.
\end{proof}

\begin{proof}[Proof of the equivalence in Theorem~\ref{thm:main}]
Necessity follows from Proposition~\ref{prop:necessary} and \eqref{eq:sup}. Conversely, let $g\in\mathcal P_m$. For each fixed real $h$, the two-gap calculation and Lemma~\ref{lem:three}, together with the zero-frequency identity, bound $\norm{B_g(h)}$ by $L_m$ at every vertex of $\mathcal P_m$. Lemma~\ref{lem:convex} extends this bound to all of $\mathcal P_m$. For positive gaps, \eqref{eq:sup} now proves \eqref{eq:main}.
\end{proof}

\section{Strictness and consequences for curves}\label{sec:consequences}

\subsection{The maximizing frequency}

The boundary of $\mathcal P_m$ was useful for proving a non-strict estimate. Positivity of all the gaps gives a stronger conclusion.

\begin{proposition}\label{prop:strict}
If $m\ge4$, $g_j>0$ for every $j$ and $\Fone(g)=0$, then
\[
 \norm{B_g(h)}<L_m\qquad(h\ne0).
\]
For $n\ge2$ the maximum in \eqref{eq:GKmax} is attained only at zero.
\end{proposition}

\begin{proof}
Let $g_*=(2/m,\ldots,2/m)$. For these gaps $W=rU$ with $r=e^{-2h/m}$. The least eigenvalue of $A_{g_*}(h)$ is
\[
 c(1+r^2)-2rc=c(1-r)^2>0\qquad(h\ne0),
\]
since $c>0$ for $m\ge4$. Choose $0<\delta<\min\{1,(m/2)\min_j g_j\}$. Then
\[
 g=\delta g_*+(1-\delta)g',\qquad
 g'=\frac{g-\delta g_*}{1-\delta}\in\mathcal P_m .
\]
For $h\ne0$ apply \eqref{eq:convex} with the strict bound for $g_*$ and the bound $L_m$ for $g'$. The second assertion follows from the strict monotonicity of the right side of \eqref{eq:GK} as a function of $\norm{B_g(h)}$.
\end{proof}

\begin{proof}[Completion of the proof of Theorem~\ref{thm:main}]
Suppose $\norm{S_\Gamma f}_2=L_m\norm{f}_2$. The multiplier representation in Proposition~\ref{prop:symbol} and Proposition~\ref{prop:strict} imply that the transform of $f$ vanishes almost everywhere outside $\{0\}$. Hence $f=0$. For a single line, by contrast, $m=2$, $g=(1,1)$ and $U^*=-U$. In this case $B_g(h)$ is unitary at every frequency.
\end{proof}

\subsection{Circular arcs and local essential norms}

\begin{corollary}\label{cor:arcs}
Let $\Gamma$ be a union of $m=2n$ circular arcs with the same two distinct endpoints and pairwise disjoint interiors. We allow arcs of generalized circles and assume distinct outgoing tangent directions at an endpoint. Measure the cyclic gaps $\pi g_j$ between these tangents. Then \eqref{eq:main} holds, and either endpoint gives the same criterion. For $m\ge4$ a minimizing configuration has no nonzero norm-attaining vector.
\end{corollary}

\begin{proof}
The transformation in Section~\ref{sec:mobius} takes the arcs to distinct rays and preserves the angles at the endpoint sent to zero. Interchanging the endpoints gives the same operator norm. Apply Theorem~\ref{thm:main} and unitary equivalence.
\end{proof}

We finish with the essential norm at smooth crossings. The localization argument below gives no corresponding formula for the global operator norm.

\begin{corollary}\label{cor:local}
Let $\Gamma$ be a closed contour without cusps, formed from finitely many simple smooth arcs with only finitely many intersections, as in~\cite[Theorem~1.3]{KS}. Assume that the complementary regions can be labelled $+$ and $-$ and the arcs oriented so that the positive side lies on the left and the negative side on the right of each arc. Assume that $\Gamma$ is smooth away from the crossings and that at each crossing the branches extend smoothly through the point with pairwise distinct tangent lines. Let $\nu(z)$ count these branches at a crossing and put $\nu(z)=1$ at a regular point. If $n=\max_{z\in\Gamma}\nu(z)$, then
\[
 \norm{S_\Gamma}_{\ess}=\cot\frac{\pi}{4n}.
\]
\end{corollary}

\begin{proof}
By the localization formula in~\cite[\S4, pp.~624--625]{KS}, the essential norm is the maximum of the local norms. At a regular point the local norm is one. At a crossing $z$ each smooth branch contributes a pair of opposite tangent rays, so the local model consists of $\nu(z)$ distinct lines. By Theorem~\ref{thm:G} its norm is $\cot(\pi/(4\nu(z)))$. This expression increases with $\nu(z)$ and equals one for $\nu(z)=1$, which also covers the case of a contour without crossings.
\end{proof}

This removes the multiplicity restriction in~\cite[Theorem~2]{GK} for the crossings in Corollary~\ref{cor:local}. If the tangent rays at a node do not pair, Theorem~\ref{thm:main} still decides whether the local norm is minimal for that number of rays. In computing the global essential norm one must then compare the local norms at all nodes.

\appendix
\section{A direct calculation for alternating gaps}\label{app:alternating}

There is a short proof of the example \eqref{eq:six} which avoids the three-gap determinant. It also gives an entire family of configurations without opposite rays. We use the cyclic block decomposition familiar from the equally spaced case in~\cite[\S3]{KS}, here with two different weights.

\begin{proposition}
Let $n\ge2$, $m=2n$, and $g_{2j}=a$, $g_{2j+1}=b$ for $0\le j<n$, where $a,b>0$ and $a+b=2/n$. Then $\norm{B_g(h)}<L_m$ for $h\ne0$ and $\norm{S_\Gamma}=L_m$. If $n$ is odd and $a\ne b$, there is no opposite pair.
\end{proposition}

\begin{proof}
Let $r=e^{-ha}$, $t=e^{-hb}$, and let $V$ be the antiperiodic shift on $\C^n$ given by $V(z_0,\ldots,z_{n-1})=(z_1,\ldots,z_{n-1},-z_0)$. Grouping the even and odd coordinates separately gives
\[
 W=\begin{pmatrix}0&rI\\ tV&0\end{pmatrix},\qquad
 A_g(h)=\begin{pmatrix}
 c(1+t^2)I&-rI-tV^*\\
 -rI-tV&c(1+r^2)I
 \end{pmatrix}.
\]
Diagonalizing $V$ yields two-dimensional blocks indexed by $\zeta^n=-1$. Their determinants are least when $\re\zeta=\cos(\pi/n)=2c^2-1$. The smallest determinant equals
\begin{align*}
 &c^2(1+r^2)(1+t^2)-r^2-t^2-2rt(2c^2-1)\\
 &\qquad=c^2(1-r^2)(1-t^2)+(2c^2-1)(r-t)^2 .
\end{align*}
For $h\ne0$ the first term is positive, and the second is nonnegative since $m\ge4$. The diagonal entries are positive. The norm assertions follow from \eqref{eq:psd} and \eqref{eq:sup}.

For odd $n$, any $n-1$ or $n+1$ successive gaps sum to $(n-1)/n$ or $(n+1)/n$, respectively. Thus only a sum of $n$ successive gaps could equal one. The two possible sums are $1\pm(a-b)/2$, neither of which is one when $a\ne b$.
\end{proof}

\section{A transfer matrix proof of the vertex estimates}\label{app:transfer}

The transfer matrix for \eqref{eq:A} gives another interpretation of the first Fourier coefficient. The coefficient of $h^2$ in its trace at zero frequency is $-|\Fone(g)|^2$. The argument below can replace both the endpoint calculation and Lemma~\ref{lem:three}.

\subsection{The antiperiodic condition}

Use the matrices
\[
 D(t)=\diag(e^t,e^{-t}),\qquad
 R(\beta)=\begin{pmatrix}\cos\beta&-\sin\beta\\ \sin\beta&\cos\beta\end{pmatrix},
\]
and form the product
\[
 T(h)=D(hg_{m-1})R(\alpha)\cdots D(hg_0)R(\alpha),
 \qquad \tau(h)=\tfrac12\tr T(h).
\]
The trace of a one-period transfer matrix is the usual discriminant in the theory of periodic difference equations, see for example~\cite[\S2.2]{DKS}. Here the equation $A_g(h)v=0$ reads
\[
 r_{j+1}v_{j+2}=c(1+r_j^2)v_{j+1}-r_jv_j .
\]
Writing $y_j=(cv_j-r_jv_{j+1})/s$, the equation becomes
\[
 \binom{v_{j+1}}{y_{j+1}}=D(hg_j)R(\alpha)\binom{v_j}{y_j}.
\]
Both coordinates are antiperiodic. Conversely, each initial vector in $\ker(T(h)+I_2)$ yields an antiperiodic solution by the recurrence. Thus
\begin{equation}\label{eq:trcrit}
 \dim\ker A_g(h)=\dim\ker(T(h)+I_2),\qquad
 \det(T(h)+I_2)=2+2\tau(h),
\end{equation}
where the last identity uses $\det T(h)=1$.

At a two-gap vertex the two positive entries are one and are $n$ positions apart. Cyclically permuting the invertible factors gives a matrix similar to $T(h)$ and equal to
\[
 D(h)R(\pi/2)D(h)R(\pi/2)=-I_2 .
\]
The nullity of $A_g(h)$ is therefore two for all real $h$. This Hermitian matrix is positive semidefinite at zero, so continuity and constant nullity give positive semidefiniteness for all $h$.

\subsection{A trace identity for three gaps}

For every $g\in\Delta_m$ we have
\begin{equation}\label{eq:trfirst}
 \tau(h)=-1-\tfrac12|\Fone(g)|^2 h^2+O(h^3)\qquad(h\to0).
\end{equation}
Indeed, put $Z=\diag(1,-1)$ and expand $D(hg_j)=I_2+hg_jZ+h^2g_j^2 I_2/2+O(h^3)$. The constant product is $R(\pi)=-I_2$, and the linear terms have zero trace. The quadratic term from a single factor contributes $-g_j^2/2$ to the half-trace. For $j<k$, the two linear terms contribute
\[
 \tfrac12g_jg_k\tr\big(ZR((k-j)\alpha)Z R((m-k+j)\alpha)\big)
 =-g_jg_k\cos(2(k-j)\alpha),
\]
since $ZR(t)Z=R(-t)$. Summing proves \eqref{eq:trfirst}.

Now take a three-gap vertex of $\mathcal P_m$, with the notation of \eqref{eq:cuts} and \eqref{eq:angles}. The zero gaps allow the rotations to be combined, giving
\[
 \tau(h)=\tfrac12\tr\big(
 D(hb_3)R(\beta_3)D(hb_2)R(\beta_2)D(hb_1)R(\beta_1)\big).
\]
Put $l=\prod_i\cos\beta_i$, $w_i=\sin\beta_i\sin\beta_{i+1}\cos\beta_{i+2}$ and $\delta_i=2-2b_i$. Then
\begin{equation}\label{eq:trthree}
 \tau(h)=l\cosh(2h)-\sum_i w_i\cosh(\delta_i h).
\end{equation}
To see this, index the two diagonal entries of each $D$ by signs. Choosing the same sign three times gives the first term. When the sign at $i$ differs from the other two, the two off-diagonal entries from $R(\beta_i)$ and $R(\beta_{i+1})$ have opposite signs. Pairing this choice with its global sign reversal gives the term with coefficient $-w_i$.

Since $\Fone(g)=0$, comparing \eqref{eq:trthree} with \eqref{eq:trfirst} gives $4l=\sum_i w_i\delta_i^2$. Consequently
\[
 \tau(h)+1=\sum_{k=2}^{\infty}\frac{h^{2k}}{(2k)!}
   \sum_i w_i\delta_i^2\big(2^{2k-2}-\delta_i^{2k-2}\big).
\]
By \eqref{eq:angles}, $l,w_i>0$. Also $|\delta_i|<2$, so every inner sum is positive. Hence $A_g(h)$ is nonsingular for $h\ne0$ by \eqref{eq:trcrit}.

To fix the inertia, let $h\to+\infty$. The three positive gaps cut the shift into chains of lengths $\ell_i$. After a diagonal change of signs, the limiting blocks of $A_g(h)$ have diagonal $c,2c,\ldots,2c$ and adjacent entries $-1$. Their successive leading principal minors are $\cos(k\alpha)$, $1\le k\le\ell_i$, by the recurrence with initial values $1,c$. They are positive since $\ell_i<m/2$. Thus $A_g(h)$ is positive definite for large $h$, and nonsingularity gives the same conclusion for all $h>0$. For $h<0$ use $B_g(-h)=-B_g(h)^T$, which follows from \eqref{eq:entries}. This completes the alternative proof.

The trace calculation also identifies the determinant in Section~\ref{sec:three}. In the notation of \eqref{eq:H} and \eqref{eq:det}, put $U_0=u_1u_2u_3$. Since $U_0 l=K$, $U_0 w_i=t_{i+2}$ and
\[
 \frac{p_i^2+(p_{i+1}p_{i+2})^2}{2P}=\cosh(\delta_i h),
\]
comparison of \eqref{eq:det} and \eqref{eq:trthree} gives
\[
 \det H(h)=P U_0\big(2+\tr T(h)\big).
\]
Thus the two computations detect the same singularities. The proof in Section~\ref{sec:three} determines the sign of the form by its principal minors, while the transfer argument fixes the inertia at large positive frequency.

\begin{remark}[A polygon associated with the gaps]\label{rem:bicycle}
The first Fourier coefficient also has a geometric interpretation in the transfer matrix formulation. With $Z$ as above put
\[
 J(\phi)=R(\phi/2) Z R(-\phi/2)
        =\begin{pmatrix}\cos\phi&\sin\phi\\
                           \sin\phi&-\cos\phi\end{pmatrix}.
\]
Moving all the rotations in $T(h)$ to the right and using $R(m\alpha)=-I_2$ gives
\[
 -ZT(h)Z
 =\exp\big(hg_{m-1}J(2m\alpha)\big)\cdots
   \exp\big(hg_0J(2\alpha)\big).
\]
For $h>0$ this product gives the linear evolution of the bicycle system along the polygonal path with successive edge vectors $-2hg_j e^{2\ii(j+1)\alpha}$ in the unit-length convention of Bor, Hern\'andez-Lamoneda and Tabachnikov~\cite[(7)]{BHT}. Indeed, an edge $(X,Y)$ contributes the exponential of
$-\tfrac12\left(\begin{smallmatrix}X&Y\\Y&-X\end{smallmatrix}\right)$.
The path closes exactly when $\Fone(g)=0$. In that case the product is the linear bicycle monodromy, and a three-gap vertex gives a triangle. The minus sign in the displayed identity changes the eigenvalue $-1$ in \eqref{eq:trcrit} into $+1$ in the linear bicycle system. For rotation numbers of smooth closed tracks see Li, Wei, Zhang and Zhou~\cite{LWZZ}. The vertex estimates above use only the finite products.
\end{remark}

\section*{Declarations}

\textbf{Data and code availability.} The proofs in this article require no external datasets. The main results have been formalized in Lean~4 using Mathlib. The source code and instructions for reproducing the verification are available in the GitHub repository \url{https://github.com/renhu9120/galperin-krupnik-conjecture}.

\textbf{Use of generative AI.} The authors used OpenAI tools, including Codex, to search the literature, check mathematical arguments, revise the manuscript and formalize the main results in Lean. The authors take full responsibility for the mathematical arguments, the formalization, and the final text.

\end{document}